\pdfoutput=1
\documentclass[journal]{IEEEtran}
\usepackage{amsmath,amsfonts}
\usepackage{url}
\usepackage{graphicx}
\usepackage{cite}
\usepackage{siunitx}
\usepackage{xcolor}
\newcommand{\RR}{{\mathbb{R}}} % reals
\newcommand{\calM}{{\mathcal{M}}}

\begin{document}
	
	\title{Modernization of an Optimization Algorithm Operated for Short-Term Load Forecasting in Quebec}
	
	\author{Pierre~Borie, Alain~Marcotte, Fabian~Bastin, and~Stéphane~Dellacherie
		 % <-this % stops a space
		\thanks{This work has been submitted to the IEEE for possible publication. Copyright may be transferred without notice, after which this version may no longer be accessible.}
		\thanks{This work was supported by Hydro-Québec, IVADO, and MITACS through grants IT25656, IT28724, IT36208, IT38322, and IT40867. The work of F. Bastin was also supported by the Natural Sciences and Engineering Research Council of Canada (NSERC) through Discovery Grant RGPIN-2022-04400.}
		\thanks{P. Borie and F. Bastin are with the Department of Computer Science and Operations Research, University of Montreal, Montreal, QC, Canada (e-mail: pierre.borie@umontreal.ca, bastin@iro.umontreal.ca).}% <-this % stops a space
		\thanks{A. Marcotte and S. Dellacherie are with the Supply and Demand Forecasting team, Hydro-Québec, Montreal, QC, Canada (e-mail: marcotte.alain3@hydroquebec.com, dellacherie.stephane@hydroquebec.com). S. Dellacherie is also with the Department of Computer Science, Université du Québec à Montréal, Montreal, QC, Canada.}
		
}
	
	\markboth{}%
	{P. Borie \MakeLowercase{\textit{et al.}}: Modernization of an Optimization Algorithm Operated for Short-Term Load Forecasting in Quebec}
	%\IEEEpubid{pubid} % Commenté: sera rempli par l'éditeur après acceptation
	
	\maketitle
	
	\begin{abstract}
		We report on the modernization of a nonlinear least-squares solver used in a short-term electricity load forecasting system operated by Hydro-Québec, the public utility of the province of Quebec, Canada. The solver, ENLSIP, is a Fortran library that has been in production use since 2003 to calibrate a nonlinear regression model whose parameters are re-estimated daily. Growing maintenance difficulties, compatibility issues, and the need to accommodate larger datasets and additional weather features motivated its conversion to the Julia programming language. We describe the conversion strategy, a Fortran–Julia interface that allows existing Fortran routines to be called from Julia without modification, and the two-stage validation process conducted to assess the reliability of the new implementation. On benchmark problems from the nonlinear programming literature, both versions converge to the same solutions and differ only in the number of iterations performed. On operational calibration instances derived from Hydro-Québec data, the forecast errors of the Julia implementation are equivalent to those of the production version. The Julia version is currently slower, but remains well within the time budget of the overnight calibration. Beyond these results, we share the incremental process adopted to safely replace a legacy system in a critical industrial environment.
	\end{abstract}

	\section{Introduction}\label{sec:intro}
	
	\IEEEPARstart{H}{ydro-Québec} (HQ) is a public company in charge of the generation, transmission and distribution of electricity for the province of Quebec in Canada.
	Thanks to the important water resources available in the province, nearly 90\% of the electricity produced in Quebec comes from hydroelectric power plants, which makes it the main source of energy used to satisfy the needs of its clients~\cite{hqreport:2023}.
	Such a reliance on a single source of energy implies a greater sensitivity to load variability and urges the need to predict electricity demand as accurately as possible. Those aspects, combined with an increase in electricity demand in Quebec since the late 1970s, led HQ to develop efficient and reliable load forecasting~\cite{grenieretal:2006}.
	
	This paper deals with short-term load forecasting (STLF), which consists in predicting electricity demand over intervals ranging from a few hours to a week in advance. It is at the interface of the company's strategic planning and operational activities. Accurate forecasts make it possible to adjust production to the needs of the population and to the state of the electricity market, and also play an important role to schedule maintenance operations.
	The main challenge in STLF lies in developing a model that manages to capture well the impact of weather on electricity consumption. To address it, a variety of techniques have been explored by both the industrial sector~\cite{grenieretal:2006,papalexopouloshesterberg:1990} and academics~\cite{amral-etal:2007,ceperic-etal:2013}, and the choice among them has implications not only for forecast accuracy but also for operational decision-making~\cite{hahn-etal:2009}.
	
	Approaches based on regression techniques are among the first ones to have been studied. Models based on linear~\cite{papalexopouloshesterberg:1990,amral-etal:2007} or nonlinear~\cite{grenieretal:2006} equations provide accurate forecasts and have the advantage of highlighting the relative influence of parameters in an understandable way. Pattern-based local linear regression, which fits separate linear models over clusters of historically similar load patterns, offers a flexible middle ground between global linear models and fully nonlinear ones~\cite{dudek:2016}. Models based on time series analysis~\cite{haganbehr:1987,leeko:2011,david-etal:2023} share these interpretability properties while additionally exploiting the auto-correlation structure of the load signal.
	Machine learning techniques, with models built on neural networks~\cite{hippert-etal:2001,rafiei-etal:2018} or support vector machines~\cite{ceperic-etal:2013,fanchen:2006} for instance, have gained in popularity in recent years. More recently, deep learning approaches, particularly recurrent architectures such as long short-term memory (LSTM) networks~\cite{kong-etal:2019}, have further extended the capabilities of neural network-based forecasting systems. The resulting models are more difficult to interpret but have been shown to be effective for capturing complex and nonlinear relationships between variables that can be hardly captured by more traditional models~\cite{takiyarsingh:2015}. We refer the reader to~\cite{kondaiah-etal:2022,hou-etal:2022} for more comprehensive reviews of STLF techniques.
	
	From an operational point of view, these systems are used in a critical context where the forecasting service must be ensured daily and without any interruption. The parameters are estimated every night for the next day by running the calibration process overnight, which is the task performed by the solver considered in this paper. From this set of parameters, the forecasts are then updated hourly, and model parameters must sometimes be adjusted within a 10-minute time window through a distinct procedure that falls outside the scope of this paper. For this type of industrial activities, once robust and accurate tools are in place, modifying them is a difficult task that might even seem unnecessary at first sight. However, issues might appear and weaken the reliability of the systems in use. It is the case for one of the HQ's STLF systems that relies on a Fortran77 optimization library. The algorithm source code is becoming more difficult to maintain, as compatibility issues with related systems start to appear. In order to facilitate the long-term maintenance of its patrimonial software, HQ is starting to transition toward more modern programming languages. Furthermore, the lack of scalability of the underlying optimization method prevents from augmenting the model with additional features provided by upgraded weather stations, or to calibrate the parameters with larger datasets, the latter being more available thanks to the widespread use of smart electricity meters. Such enhancements would make the model able to capture more accurately new social habits, such
	as teleworking or the increase in electric transportation, and the impacts of climate changes. Working on the improvement of such legacy systems is a first modernization axis but it is not the only one explored by HQ.
    New models, based on deep neural networks architecture, have also been developed and deployed into the forecasting production environment of HQ, alongside the standard regression models currently in use. First operational observations show that the Artificial Intelligence (AI) models have a forecasting accuracy comparable to the legacy models and also require less manual parameter modifications. It is worth noting that the latter aspect tends towards a favorable long-term maintenance. However, a comparison of the two approaches --- top-down and bottom-up --- is not one-sided. On the one hand, the physics-based models have an easier interpretability and benefit from a long-term operational experience. On the other hand, the AI models have improved results on more complex conjunctions that the former fail to capture but can also output unexpected results when exposed to new data not represented by the training set. Therefore, a complementary use of these models enables combining their strengths, which results in a more robust and reliable forecasting overall~\cite{eren2024comprehensive}.
	
	This highlights the necessity to maintain and modernize the STLF legacy systems currently used by HQ but such projects require anticipation and caution, as the robustness and continuity of the service must remain the main priorities.
	This paper outlines the strategy that has been implemented to tackle this problem. Section~\ref{sec:pb-formulation} presents the model calibration problem and the parameter estimation process used to date. In Section~\ref{sec:fortran-julia-conversion}, we focus on the conversion of the aforementioned optimization library into the Julia programming language~\cite{bezanson-etal:2017} and present associated numerical experiments in Section~\ref{sec:experiments}. Section~\ref{sec:conclusion} gives a conclusion and perspective on the research conducted.
	
	\section{Problem Formulation and Solving}\label{sec:pb-formulation}
	
	\noindent This paper focuses on the overnight parameters estimation process. The models of interest operated by HQ for STLF belong to the class of regression-based approaches. A set of nonlinear regression functions form a model $\calM_\theta$ parameterized by a vector $\theta \in \Theta$ that maps an input state vector $x$ to a load value $y$ in megawatts (MW). The parameter values are restricted to a set $\Theta \subseteq \RR^n$ described by a mix of general equality and inequality constraints
	\begin{equation}\label{eq:constraints}
		\begin{aligned}
			&h(\theta) = 0 \\
			&g(\theta) \ge 0,
		\end{aligned}
	\end{equation}
	where $h$ and $g$ are continuous vector-valued functions. These constraints ensure the physical consistency of the model. We keep this description intentionally general, as the aim of this paper is not to discuss the modeling aspects of the STLF problem. To give an idea of the type of data involved, a state vector corresponds to climatic variables (such as temperature, wind speed, cloud cover, or precipitation indices) at a given time in year-month-day-hour format. We refer the reader to~\cite{grenieretal:2006} for more precise details on the modeling aspects. The calibration phase consists in adjusting the parameters $\theta$ such that the model best fits a set of $m$ observations $\left(x_i,y_i\right)$. This is done by solving the nonlinear least-squares problem
	\begin{equation}\label{eq:calibration_pb}
		\min_{\theta \in \Theta}\ \sum_{i=1}^{m} \left(\calM_\theta (x_i) - y_i\right)^2,
	\end{equation}
	using the ENLSIP~\cite{lindstromwedin:1988a} algorithm. It is an open-source\footnote{The original code can be retrieved at \url{http://plato.asu.edu/ftp/other_software/ENLSIP.tar.gz}} library originally written in Fortran77 and designed to solve nonlinear least-squares problems with nonlinear constraints of the form~\eqref{eq:constraints}. The solver incorporates an iterative Gauss-Newton method (see~\cite[chapter 10]{dennisschnabel:1996}) stabilized by subspace minimization with a truncated QR decomposition to handle near rank-deficiency of the Jacobian or poor local linear models far from the solution. Constraints are handled by a working-set strategy following the standard principles outlined in~\cite[chapter 6]{gillmurraywright:1981}: at each iteration, a subset of inequality constraints believed to be active at the solution is treated as equalities, and the resulting equality-constrained linear least-squares subproblem is solved using a null-space method combined with a line search~\cite{lindstromwedin:1984}. A convergence analysis of a simplified version of the algorithm is presented in~\cite{lindstromwedin:1988b} but no formal convergence proof is available for the complete ENLSIP method. However, the algorithm relies on standard techniques for which global convergence is generally expected. The convergence rate is closely related to that of the Gauss-Newton method: quadratic on zero-residual problems and at worst linear when residuals are nonzero at the solution. In their implementation, the authors augment the Gauss-Newton approximation with the second-order terms, computed via finite differences, to improve the convergence rate on nonzero-residual problems. Nevertheless, the algorithm's performance tends to deteriorate on problems with a few hundreds of parameters and constraints and more than a thousand residuals~\cite{borie-etal:2024}. An in-house Fortran90 conversion of ENLSIP has been used for the parameters estimation process since the model was launched in 2003. Throughout this paper, ENLSIP-Fortran77 designates the original implementation of~\cite{lindstromwedin:1988a}. Its published results serve as the reference in Section~\ref{subsec:bench-tests}, the benchmark problems of the literature being the only ones on which they are available. ENLSIP-Fortran90 designates the in-house conversion currently operated by HQ, and is the reference against which Enlsip.jl is compared on the operational calibration problems of Section~\ref{subsec:calibration-tests}.
	
	\section{Converting From Fortran to Julia}\label{sec:fortran-julia-conversion}
	
	\noindent The choice of the Julia language~\cite{bezanson-etal:2017} was motivated by its ability to solve the ``two-language problem'' commonly encountered in scientific computing. While interpreted languages like Python rely on libraries such as NumPy to access fast linear algebra routines (e.g., OpenBLAS~\cite{openblas}, a peer-reviewed account of which is given by~\cite{zhang-etal:2012} and whose kernels derive from GotoBLAS~\cite{gotovandegeijn:2008}, which already constitutes an upgrade over the MINPACK routines~\cite{moreetal:1980} originally used in ENLSIP), their performance severely degrades when algorithms require complex \texttt{for} loops and scalar operations that cannot be easily vectorized. Because optimization algorithms like ENLSIP rely heavily on iterative processes and active-set updates, achieving Fortran-like performance in Python would require writing the core algorithmic logic in a lower-level language like C or Cython. In contrast, Julia's Just-In-Time (JIT) compiler natively translates high-level syntax into highly optimized machine code. Furthermore, Julia's zero-overhead interoperability with C and Fortran greatly facilitates the incremental modernization process, allowing legacy subroutines to be safely called during the transition. Finally, Julia provides a rich ecosystem for mathematical optimization, with tools such as JuMP.jl~\cite{JuMP:2017} and NLPModels.jl~\cite{nlp-models:2020} that are highly adequate to model optimization problems and benchmark solvers on standard test libraries~\cite{hockschittkowski:1980,lucksanvlcek:1999}. The latter served as a reference for our conversion work, as our target was to get the two versions of ENLSIP to behave as similarly as possible.
	
	At the same time, HQ has set up a cloud server infrastructure that provides virtual machines that replicate the environment of production site servers. This greatly facilitates the smooth and safe integration of updates, or even new systems, into production setting.
    Combined with the use of an interactive language such as Julia, it creates an effective research and development workflow for improving numerical tools in active use. Optimization algorithms can be rapidly prototyped and tested on industrial-scale problems, and Julia's multiple dispatch paradigm allows the code to be progressively specialized and optimized as the implementation matures. We have followed this strategy to finalize our Julia implementation, although further performance improvements remain possible. This resulted in the release of our conversion as a Julia package~\cite{borie-etal:2024}. The latter publication describes the package itself, its API, usage examples, and a first comparison on operational instances using performance profiles. That comparison relied on an earlier state of our test harness, in which part of the model configurations were inconsistent in a way that favored the Julia implementation. The inconsistency has since been corrected, and the results reported in Section~\ref{subsec:calibration-tests} supersede those figures. The present paper complements that work by focusing on the operational deployment context, reporting key performance indicators in terms of Mean Absolute Percentage Error (MAPE) and Root Mean Squared Error (RMSE) rather than optimization-level performance profiles, describing the Fortran--Julia interface as a bridging tool for incremental migration, and framing the modernization as a reproducible process for legacy system replacement in critical environments.

	We emphasize that the conversion of ENLSIP is the first phase of a broader modernization effort. The scalability limitations of the original algorithm, illustrated by deteriorating performance on problems with hundreds of parameters and thousands of residuals~\cite{borie-etal:2024}, prevent it from accommodating the larger datasets and additional weather features that HQ's evolving operational needs require. By first ensuring that the Julia reimplementation faithfully replicates the original solver, the transition can proceed safely, and the development of an enhanced optimization method, better suited for larger-scale constrained nonlinear least-squares problems, can be pursued in a controlled manner on the same operational infrastructure. A first step in this direction is the augmented Lagrangian algorithm for constrained nonlinear least-squares proposed in~\cite{borie-etal:2026}.
	
	In the next section, we detail the numerical experiments that have been conducted to assess the validity and robustness of our implementation. 
	\section{Numerical Experiments}\label{sec:experiments}

	\noindent To not disrupt the continuity of HQ's operational activities, it is essential that the Julia version of ENLSIP replicates the results produced by the Fortran implementations it is meant to replace. The numerical experiments were designed to assess whether both versions yield equivalent results, up to acceptability criteria relevant from an operational perspective. We organized our testing strategy in two successive stages: a first stage on benchmark problems from the nonlinear programming literature, and a second stage on operational calibration problems derived directly from HQ data.
	
	\subsection{Benchmark Problems From the Literature}\label{subsec:bench-tests}
	The first batch of tests was carried out on small to moderate-scale problems from the nonlinear programming literature~\cite{hockschittkowski:1980}, for which reference starting points and optimal solutions are available. The aim was to validate the correctness of the Julia implementation and to measure how differences in the underlying numerical routines between Julia and Fortran77 propagate through the execution of ENLSIP. The Julia implementation was run on every retained problem from the reference starting points, and the results so obtained are compared with those reported for the original Fortran77 implementation by its authors in~\cite{lindstromwedin:1988a}. For each problem, we recorded the solution found and the total number of iterations performed. These are the quantities reported in~\cite{lindstromwedin:1988a}, and therefore the ones on which a comparison with the original implementation can be based. Iteration-level quantities, namely the successive values of the objective function, the norm of each search direction, the step lengths and the evolution of the active constraint set, were monitored throughout the conversion work, as they indicate reliably whether an execution follows the expected algorithmic path. They are not reported here, no counterpart being available in~\cite{lindstromwedin:1988a}. For our runs, we set the convergence tolerance to $10^{-6}$ and the maximum number of iterations to $100$, which are the default settings of the Fortran77 version used to produce the results reported in~\cite{lindstromwedin:1988a}. Retaining these defaults ensures that any observed discrepancy can be attributed to the implementation itself rather than to a different stopping rule.
	Since the benchmark problems are not large-scale, computation time was not considered a relevant comparison criterion at this stage due to different fixed setup times.
	
	Our test set is the collection of constrained problems on which the original implementation was assessed in~\cite{lindstromwedin:1988a}, from which we discarded the instances that are not informative for the comparison at hand. Problems $1$ and $2$ involve only bound constraints, while problems $28$, $48$, $51$, $52$ and $53$ are linear quadratic programs; neither category exercises the nonlinear constraint handling that constitutes the distinctive part of ENLSIP. Problem $70$ was set aside because its objective involves variables raised to the power of other variables, for which the value obtained in Julia does not coincide with the reference value. Problem $16$ was also removed, as its prescribed starting point is of poor enough quality that the number of violated inequality constraints exceeds the number of unknowns; the algorithm does not allow such a configuration and reports a failure to achieve feasibility instead of returning a solution. Problem $13$, on the other hand, was retained even though it does not satisfy the constraint qualification assumed in the framework of the method, precisely because it exercises both implementations in a degenerate setting. This selection leaves $23$ problems, whose results are reported in Table~\ref{table:enlsip-julia-fortran-comparison}.
	
	\begin{table}[htbp]
			\caption{Results obtained with Enlsip.jl compared to the results reported for ENLSIP-Fortran77 in~\cite{lindstromwedin:1988a}}
			\label{table:enlsip-julia-fortran-comparison}
			\centering
			\renewcommand{\arraystretch}{1.5}
			\begin{tabular}{|c|lr|lr|}
				\hline
				Problem &  \multicolumn{2}{c|}{Enlsip.jl}  & \multicolumn{2}{c|}{ENLSIP-Fortran77} \\
				& \multicolumn{1}{c}{$f_*$} & iter & \multicolumn{1}{c}{$f_*$} & iter \\
				\hline
				$6$  & \num{0.0} & $8$ & \num{0.0} & $8$\\
				\hline
				$13$ & \num{4.94892e-01} & $17$ & \num{4.82865e-01} & $15$\\
				\hline
				$14$ & \num{6.96732e-01}& $5$ & \num{6.96731e-01} & $4$ \\
				\hline
				$15$ & \num{1.53250e+02}& $3$ & \num{1.53250e+02} & $3$ \\
				\hline
				$17$ & \num{5.00000e-01} & $12$ & \num{5.00000e-01} & $13$ \\
				\hline
				$18$ & \num{2.50000e+00} & $9$ & \num{2.50000e+00} & $9$  \\
				\hline
				$20$ & \num{2.00994e+01} & $9$ & \num{2.00994e+01} & $6$  \\
				\hline
				$22$ & \num{5.00000e-01} & $4$ & \num{5.00000e-01} & $4$  \\
				\hline
				$23$ & \num{1.00000e+00} & $8$ & \num{1.00000e+00} & $8$  \\
				\hline
				$26$ & \num{3.79072e-22} & $14$ & \num{3.10818e-25} & $6$\\
				\hline
				$27$ & \num{2.00000e-02} & $20$ & \num{2.00000e-02} & $13$\\
				\hline
				$30$ & \num{5.00000e-01} & $10$ & \num{5.00002e-01} & $9$\\
				\hline
				$31$ & \num{3.00000e+00} & $7$ & \num{3.00000e+00} & $10$\\
				\hline
				$32$ & \num{5.00000e-01} & $2$ & \num{5.00000e-01} & $2$\\
				\hline
				$42$ & \num{6.92893e+00} & $8$ & \num{6.92893e+00} & $7$ \\
				\hline
				$46$ & \num{9.56015e-22} & $17$ & \num{1.00231e-15} & $13$\\
				\hline
				$49$ & \num{1.69407e-21} & $18$ & \num{1.77614e-15} & $14$\\
				\hline
				$50$ & \num{1.23260e-32} & $6$ & \num{2.01985e-17} & $6$\\
				\hline
				$57$ & \num{1.42298e-02} & $4$ & \num{1.42298e-02} & - \\
				\hline
				$60$ & \num{1.62841e-02} & $10$ & \num{1.62841e-02} & $10$ \\
				\hline
				$65$ & \num{4.76764e-01} & $11$ & \num{4.76764e-01} & $9$ \\
				\hline
				$77$ & \num{1.20753e-01} & $17$ & \num{1.20753e-01} & $11$\\
				\hline
				$79$ & \num{3.93884e-02} & $6$ & \num{3.93884e-02} & $5$\\
				\hline
			\end{tabular}
	\end{table}
	
	Problems are designated in the table by their number in~\cite{hockschittkowski:1980}. For each version, $f_*$ is the value of the least-squares objective at the point returned by the solver, expressed as half the sum of the squared residuals, that is half the objective of a problem written in the form~\eqref{eq:calibration_pb}, and iter is the number of iterations performed. A dash indicates a quantity that is not available, which occurs for the iteration count of problem $57$, not reported in~\cite{lindstromwedin:1988a}. No entry in the table corresponds to a failure. The only problem on which one was observed is problem $16$, which is excluded from the selection for the reason given above.
	
	Both versions return the same solution on the large majority of the retained problems. For $18$ of the $23$ instances, the two values of $f_*$ agree within the prescribed tolerance, and in most cases to all reported digits. Four of the five remaining problems, namely $26$, $46$, $49$ and $50$, have a zero optimal objective value, and the two solvers merely stop at different points along the descent towards zero, the Julia version reaching the lower value on $46$, $49$ and $50$ and the Fortran one on $26$. In all four cases both values are numerically zero, so that the apparent gap carries no practical significance. The last one is problem $13$, which does not satisfy the constraint qualification assumed by the method. Both versions stop short of the expected optimum, at slightly different points, which is the behavior one expects in such a degenerate case. The values reported for the Fortran version are those published in~\cite{lindstromwedin:1988a} with six significant digits, so that agreement is assessed up to the precision of the published figures. No instance in the table exhibits a discrepancy that would indicate that the two implementations converge to different solutions.
	
	The number of iterations exhibits more frequent, but consistently small, differences. Both versions perform the same number of iterations on eight of the $22$ problems for which the two counts are available, and differ by at most three iterations on nine more, the Julia version being generally the one that performs the additional iterations. Wider gaps appear on problems $26$, $27$, $46$, $49$ and $77$, ranging from four to eight iterations. Such deviations are expected. The two implementations rely on distinct linear algebra backends, so that the intermediate quantities computed along the iterations, in particular those related to the search directions and step lengths, differ by small amounts that accumulate over the course of the execution. This is enough to trigger the stopping criterion a few iterations earlier or later without altering the point that is eventually returned. We therefore attribute these differences to the numerical environment rather than to any algorithmic discrepancy.
	
	Overall, the two implementations exhibit very similar behavior on this test set, the differences being confined to the number of iterations performed and to problems that are degenerate or whose optimal objective value is zero. These results provide a first level of confidence in the validity of the Julia conversion.
	
	\subsection{Operational Calibration Problems}\label{subsec:calibration-tests}
	
	More ambitious tests were then conducted on problems derived from the model calibration process to which ENLSIP is applied at HQ. For this purpose, we used operational data collected from 2017 to 2021. By varying the set of selected features, we derived multiple calibration scenarios on which both versions of ENLSIP could be compared in conditions representative of real deployment. These instances are simplified with respect to the full overnight calibration problem described in Section~\ref{sec:pb-formulation}. However, they retain the essential structural characteristics of the production setting and thus allow for a realistic and operationally relevant comparison of both implementations.
	
	Each instance is identified by a four-character code, where each character encodes a specific modeling choice. The first character, taking values \texttt{n}, \texttt{o}, or \texttt{M}, identifies the subset of model parameters that are estimated during the optimization procedure. The second character is an integer between $1$ and $3$ and specifies the length of the historical period from which residuals are drawn, ranging from 5 weeks to 18 months; this directly controls the value of $m$ in~\eqref{eq:calibration_pb}. The third character takes value \texttt{A} and refers to the target forecasting season, in that case the autumn season. It has no incidence on the problem formulation and is for internal indexing convenience. Finally, the fourth character, which takes values $0$, $2$, $3$, $4$ and $5$, selects the initial parameter values, thereby defining the starting point of the optimization procedure. Combining these choices yields a total of 45 problem instances, with parameter dimensions ranging from $230$ to $627$, residual counts ranging from $840$ to $14{,}040$, and total constraint counts ranging from $445$ to $690$. This diversity in scale and conditioning makes the benchmark particularly well-suited to assess the robustness of our implementation.
	
	A key enabler of this test campaign was the development of a Fortran–Julia interface, allowing the residual and constraint functions provided by HQ, currently implemented in Fortran90, to be called directly within the Julia version of ENLSIP without requiring their conversion. Beyond its utility for testing, this interface constitutes a valuable bridging tool that enables HQ to progressively transition toward a more modern computational environment while preserving continuity with existing code bases.
	
\begin{figure}
		\centering
		\includegraphics[width=\columnwidth]{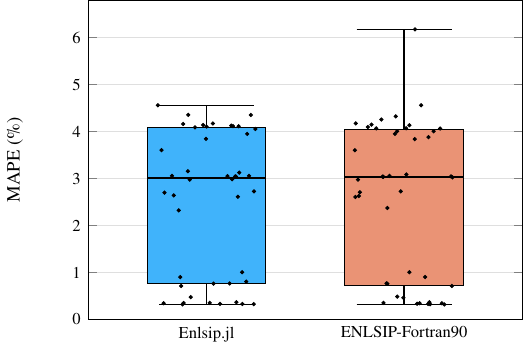}
		\caption{Box diagrams of the resulting MAPE for Enlsip.jl (blue) and ENLSIP-Fortran90 (orange) on 44 instances of the model calibration.}
		\label{fig:mape_box_diagram}
	\end{figure}

\begin{figure}
		\centering
		\includegraphics[width=\columnwidth]{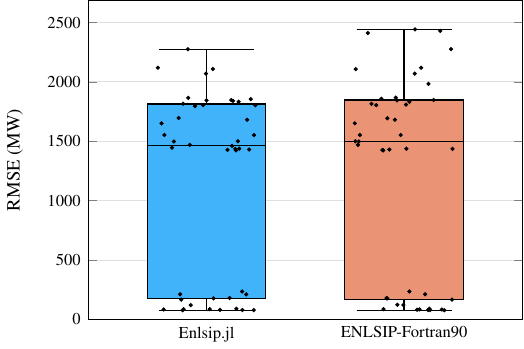}
		\caption{Box diagrams of the resulting RMSE for Enlsip.jl (blue) and ENLSIP-Fortran90 (orange) on 44 instances of the model calibration.}
		\label{fig:rmse_box_diagram}
	\end{figure}

	Using this interface, all 45 instances were run through both versions of ENLSIP. In order to align with operational requirements, we set the convergence tolerance to $10^{-5}$ for these tests. Because the operational calibration problems are more ill-conditioned than the benchmark problems from the literature, numerical errors are more likely to accumulate and may cause small discrepancies in the number of iterations performed. For this reason, we shifted the focus of the comparison to the final value of the objective function and to the impact of the calibrated parameters on forecast quality. One instance, \texttt{n2A0}, was excluded from the analysis due to observed inconsistencies in its problem data\footnote{Historical data corruption for this specific period led to numerical singularities that prevented convergence in both solvers.}. Both indicators are computed from the load forecasts produced by the calibrated model over the forecasting period targeted by the instance. Writing $y_t$ for the load observed at hour $t$, $\hat{y}_t$ for the load predicted by the model, and $T$ for the number of hours in that period,
	\begin{equation}\label{eq:metrics}
		\begin{aligned}
			\mathrm{MAPE} &= \frac{100}{T}\sum_{t=1}^{T}\left|\frac{\hat{y}_t - y_t}{y_t}\right|, \\
			\mathrm{RMSE} &= \sqrt{\frac{1}{T}\sum_{t=1}^{T}\left(\hat{y}_t - y_t\right)^2},
		\end{aligned}
	\end{equation}
	the former being expressed in percent and the latter in megawatts. Both therefore measure the operational consequence of a change of solver, rather than the value attained by the least-squares objective~\eqref{eq:calibration_pb}. The distributions of both metrics across the remaining instances are displayed as box plots with overlaid individual values in Figs.~\ref{fig:mape_box_diagram} and~\ref{fig:rmse_box_diagram}.
	
	The box plots reveal that both implementations produce forecast errors of nearly identical distribution, summarized in Table~\ref{table:error_metrics}. The medians differ by less than $0.02$ percentage point of MAPE and by $34$~MW of RMSE, and the interquartile ranges are indistinguishable, $3.319$ against $3.325$ for MAPE. Since the same $44$ instances are solved by both implementations, the appropriate comparison is a paired one. The two MAPE values agree to within $10^{-3}$ on $17$ instances, and the median paired difference is $1.3 \times 10^{-4}$ percentage point. A Wilcoxon signed-rank test on the paired MAPE values yields $p = 0.028$, marginally in favor of ENLSIP-Fortran90, while the same test applied to the RMSE values is not significant ($p = 0.12$). The slight advantage that Enlsip.jl exhibits in mean MAPE is attributable to a single instance, \texttt{M3A2}, on which the Fortran run stalls in a cycle of restarts and returns a MAPE of $6.17$ against $2.98$; discarding it reverses the sign of the mean MAPE difference, while the mean RMSE difference, which is not statistically significant, decreases from $60$ to $39$~MW. We therefore conclude that the two implementations produce operationally equivalent forecast errors, which is precisely the outcome sought from a faithful conversion, rather than that either one is more accurate than the other.

	\begin{table}
		\caption{Distribution of the forecast error metrics over the $44$ calibration instances}
		\label{table:error_metrics}
		\centering
		\renewcommand{\arraystretch}{1.5}
		\begin{tabular}{| l | r | r | r |}
			\hline
			& Median & IQR & Mean \\
			\hline
			MAPE (\%), Enlsip.jl & $3.013$ & $3.319$ & $2.509$ \\
			\hline
			MAPE (\%), ENLSIP-Fortran90 & $3.031$ & $3.325$ & $2.579$ \\
			\hline
			RMSE (MW), Enlsip.jl & $1465$ & $1636$ & $1171$ \\
			\hline
			RMSE (MW), ENLSIP-Fortran90 & $1499$ & $1678$ & $1231$ \\
			\hline
		\end{tabular}
	\end{table}

	The comparison would be incomplete without the termination status returned by the solver. On these instances, both implementations stop on an abnormal criterion in the large majority of cases: $36$ of the $44$ instances for Enlsip.jl and $34$ for ENLSIP-Fortran90. In both cases the dominant criterion is the one signalling that the latest Gauss-Newton direction fails to be a descent direction for the merit function, with $28$ and $29$ occurrences respectively. This is consistent with the scalability limitation recalled in Section~\ref{sec:pb-formulation}, these instances involving several hundreds of parameters and up to $14{,}040$ residuals, and it is one of the motivations for the development of an enhanced method. The two implementations agree on the nature of the termination, normal or abnormal, on $42$ of the $44$ instances, and return exactly the same status on $32$ of them. Given how ill-conditioned these problems are, this concordance is a stronger indication that the two codes follow the same algorithmic behavior than the agreement of the error metrics alone. The statuses differ on the remaining $12$ instances. On six of them, Enlsip.jl stalls without reaching feasibility, whereas ENLSIP-Fortran90 stops on the descent criterion on four and, on the other two, stalls in a cycle of restarts, exhausting the budget that the solver applies jointly to iterations and restarts without advancing the iterate. ENLSIP-Fortran90 stalls in the same way on two further instances, on which Enlsip.jl stops on the descent criterion. One of them is \texttt{M3A2}, which is why the difference in mean error discussed above must not be read as an accuracy advantage of the Julia version. On the last four instances, ENLSIP-Fortran90 terminates normally. Enlsip.jl does so as well on two of them, with a different combination of satisfied convergence criteria, and stops on an abnormal criterion on the other two, which are the only instances on which the two implementations disagree on the nature of the termination.
	
	Regarding computation times, we report the mean CPU time averaged over instances sharing the same feature configuration but differing only in their starting point. These results are presented in Table~\ref{table:mean_cpu_times}. ENLSIP-Fortran90 is consistently faster, with speedup factors ranging roughly from $1.2$ to $5.3$ depending on the instance group. This gap is most pronounced on smaller problems (instances in the \texttt{x1A} groups) where the Julia implementation incurs a proportionally larger overhead. On the \texttt{x2A} and \texttt{x3A} groups, which involve longer data periods, the relative difference narrows, with factors between $1.2$ and $2.5$, but remains significant. We attribute this performance gap primarily to the overhead associated with repeatedly calling the model evaluation Fortran90 routines from Julia through the inter-language interface during optimization. Additionally, the current Julia implementation has not yet been fully optimized to minimize memory allocations, which introduces Garbage Collection overhead. The fixed setup time resulting from Julia's just-in-time compilation plays a role but accounts for only a minor fraction of the discrepancy on the largest instances.
	\begin{table}
		\caption{Mean CPU time (seconds) and speedup (ratio of the mean time of Enlsip.jl to that of ENLSIP-Fortran90) by problem group, averaged over starting points. All groups are averaged over five starting points.}
		\label{table:mean_cpu_times}
		\centering
		\renewcommand{\arraystretch}{1.5}
		\begin{tabular}{| l | l | l | l |}
			\hline
			& Enlsip.jl & ENLSIP-Fortran90 & Speedup \\
			\hline
			M1A & $ 28.99 \pm 17.07$ & $ 7.22 \pm 1.27 $ & $\sim 4.0\times$ \\
			\hline
			M2A & $ 228.1 \pm 53.58 $ & $ 179.76 \pm 89.21$ & $\sim 1.3\times$ \\
			\hline
			M3A & $ 563.6 \pm 323.9 $ & $ 347.1 \pm 193.4$ & $\sim 1.6\times$ \\
			\hline
			n1A & $ 26.98 \pm 13.68$ & $ 5.09 \pm 2.92 $ & $\sim 5.3\times$ \\
			\hline
			n2A & $ 79.74 \pm 39.14 $ & $ 49.20 \pm 23.71$ & $\sim 1.6\times$ \\
			\hline
			n3A & $ 192.22 \pm 94.84$ & $ 78.44 \pm 29.75$ & $\sim 2.5\times$ \\
			\hline
			o1A & $ 29.71 \pm 8.31$ & $ 7.19 \pm 1.47$ & $\sim 4.1\times$ \\
			\hline
			o2A & $ 197.0 \pm 51.87$ & $ 165.6 \pm 98.16$ & $\sim 1.2\times$ \\
			\hline
			o3A & $ 452.2 \pm 190.9 $ & $ 236.0 \pm 143.3$ & $\sim 1.9\times$ \\
			\hline
		\end{tabular}
	\end{table}
	
    While these results indicate a consistent speed downgrade for the Julia implementation relative to ENLSIP-Fortran90, the relevant operational criterion is not the ratio between the two implementations, but whether the calibration completes within the overnight window allotted to it, which is of the order of several hours. The largest mean time reported in Table~\ref{table:mean_cpu_times} remains well below that budget, so the observed slowdown does not, in itself, compromise the viability of the Julia version for the overnight estimation process. Establishing this under real conditions still requires a deployment in a production-like environment, as the instances used here are simplified with respect to the full calibration problem. The numerical reliability demonstrated in both stages of the validation tests nonetheless provides a sound basis to proceed with such an integration, as the correctness of the results produced by the Julia version has been established to a sufficient degree of confidence.
	
	\section{Conclusion and Perspectives}\label{sec:conclusion}
	
	\noindent This paper has presented the modernization of ENLSIP, a nonlinear least-squares solver originally written in Fortran77, whose Fortran90 conversion has been central to HQ's STLF operations since 2003. We described its conversion into the Julia programming language and reported the numerical experiments conducted to validate the resulting implementation against the original.
	
	From a technical standpoint, the Julia implementation was shown to be numerically reliable. On benchmark problems from the nonlinear programming literature, both versions returned the same solutions, with objective function values agreeing within the prescribed tolerance on every instance except the degenerate one and those whose optimal objective value is zero. The number of iterations performed occasionally differed by a few units, an effect we attribute to the distinct linear algebra backends rather than to any algorithmic discrepancy. On operational calibration problems derived from HQ data, the forecast errors produced by the Julia version were equivalent to those of ENLSIP-Fortran90, the paired differences being negligible in operational terms. The main limitation identified is computational: the Julia implementation is currently slower than ENLSIP-Fortran90 across all tested problem groups, although the measured times remain well within the overnight window allotted to the calibration. Nevertheless, further performance optimizations are feasible, as the current implementation has not yet been fully tuned. The Julia package is publicly available~\cite{borie-etal:2024} and constitutes a functional, maintainable replacement for the legacy solver.
	
	Beyond these technical results, this paper is intended as a shared account of the process put in place to approach the replacement of a critical legacy system. Such systems cannot be updated overnight: the continuity of service is a hard constraint, and any modification must be introduced gradually and with thorough validation at each step. The strategy adopted here, i.e. converting the existing solver before developing any algorithmic improvements, reflects this imperative. By first ensuring that the new implementation faithfully replicates the behavior of the original, the transition to Julia can proceed safely and the development, testing and deployment of an enhanced method can be pursued in a controlled manner. The development of a Fortran–Julia interface, which allows legacy Fortran90 routines to be called from Julia without conversion, illustrates this incremental philosophy: it makes the transition possible while preserving the continuity of existing code bases. We believe that such step-by-step procedures, combining rigorous validation with careful deployment, are broadly applicable to similar modernization efforts in industrial environments. The work conducted here has contributed to establishing robust internal practices at HQ that will remain relevant when future transitions to yet another language, or to a new system architecture, will again be required.
	
	An avenue for additional research and operationalization deserving particular attention is the use of large language models (LLMs) to assist with code conversion tasks. The present Julia implementation was developed without the use of such tools, which were less mature at the time the project was initiated. However, the rapid progress of LLMs in code understanding and generation suggests that they could substantially reduce the manual effort involved in translating a legacy codebase from one language to another. Beyond syntactic translation, LLMs could assist in identifying numerical pitfalls and suggesting idiomatic reformulations. Of course, any such AI-assisted conversion would still require close human supervision, particularly in safety-critical industrial contexts where the correctness of numerical routines cannot be assumed without careful verification. We view LLM-assisted conversion as a promising complement to the kind of structured validation process described in this paper, and anticipate that future modernization projects of this type could benefit from integrating these tools into their workflow. This, however, introduces new challenges, such as calibrating the degree of autonomy granted to such tools, that must be addressed through robust verification protocols and rigorous human oversight.

	\section*{Data and Code Availability}
	The Julia implementation of ENLSIP is open-source and publicly available as a Julia package~\cite{borie-etal:2024}. The operational data used for the calibration experiments in Section~\ref{subsec:calibration-tests} are proprietary to Hydro-Québec and cannot be shared publicly.

\section*{Acknowledgment}
The authors used Claude (Anthropic) to assist with language editing, with consistency checks between the text and the experimental results, and with the verification of the bibliography and the formatting of the figures during the revision of this manuscript. All suggestions were reviewed by the authors, who take full responsibility for the content of this paper.

% Noms de revues abreges directement dans refs.bib (IEEEabrv ne couvre pas Trans. Power Syst.).
\bibliographystyle{IEEEtran}
\bibliography{refs}

% Pierre
\begin{IEEEbiographynophoto}{Pierre Borie} received in 2021 an engineer diploma (M.Sc. degree equivalent) in aeronautics from the French Civil Aviation University (ENAC) in addition to a M.Sc. degree in operations research from the University Paul Sabatier, both in Toulouse, France. He is currently pursuing a Ph.D in computer science at the University of Montreal, Montreal, Canada. His current research focuses on nonlinear programming, especially the development of algorithms for solving constrained nonlinear least-squares problems.
\end{IEEEbiographynophoto}

% Alain
\begin{IEEEbiographynophoto}{Alain Marcotte} received his B.Sc. degree in mathematics from the University of Montreal, Montreal, Canada. He has a 40 year working experience in computer science for the industry, including 15 years in operations research. He joined Hydro-Québec in 2011 as an engineer in the Supply and Demand Forecasting team.
\end{IEEEbiographynophoto}

% Fabian
\begin{IEEEbiographynophoto}{Fabian Bastin}
	received the Ph.D. degree in applied mathematics from the University of Namur, Belgium. He is currently a Professor with the Department of Computer Science and Operations Research, University of Montreal, Montreal, QC, Canada, and a member of the Interuniversity Research Centre on Enterprise Networks, Logistics and Transportation (CIRRELT). His research interests primarily focus on stochastic optimization, nonlinear programming, and discrete choice modeling, with applications in transportation and energy systems.
\end{IEEEbiographynophoto}

% Stéphane
\begin{IEEEbiographynophoto}{Stéphane Dellacherie} 
	received a Ph.D degree in applied mathematics from the Université Paris Cité, Paris, France, in 1998. He has been an engineer at Hydro-Québec since 2016 and an associate professor with the Université du Québec à Montréal, Montreal, Canada, since 2022. Before joining Hydro-Québec, he was a visiting researcher in applied mathematics with Polytechnique Montréal, Montreal, Canada, from 2015 to 2016, a researcher in applied mathematics and scientific computing with the French Atomic Energy Commission (CEA), Saclay, France from 1995 to 2016, and an associate researcher with Jacques-Louis Lions Laboratory, Sorbonne University, Paris, France, from 2011 to 2015. 
\end{IEEEbiographynophoto}
	\vfill
	
\end{document}